\documentclass[11pt]{amsart}
\usepackage{amsmath,amssymb,latexsym,mathrsfs,amsthm,mathtools}
\usepackage[left=2.7cm,right=2.7cm,top=2.9cm,bottom=2.9cm]{geometry}
\usepackage[T1]{fontenc}
\usepackage[english]{babel}
\usepackage[expansion=false]{microtype}
\usepackage{enumitem,graphicx}
\mathtoolsset{showonlyrefs}
\usepackage[dvipsnames]{xcolor}
\usepackage{tikz}
\usetikzlibrary{arrows.meta,calc}
\usepackage[colorlinks=true,urlcolor=green!45!black,citecolor=red,linkcolor=blue,linktocpage,pdfpagelabels,bookmarksnumbered,bookmarksopen]{hyperref}
\usepackage{etoolbox}
\usepackage{orcidlink}
\usepackage[bibstyle =numeric, backend=biber, firstinits=true, backref=true, sortcites=true]{biblatex}

\newcommand{\derW}{\tau} 

\DeclareFieldFormat{journaltitle}{#1} 
\DeclareFieldFormat[article]{title}{\mkbibemph{#1}} 
\DeclareFieldFormat[book]{title}{\mkbibquote{#1}} 
\renewbibmacro*{finentry}{%
	\setunit{\adddot\space}
	\iflistundef{pageref}
	{}
	{\printlist[pageref][-\value{listtotal}]{pageref}}}
\renewbibmacro*{pageref}{%
	\iflistundef{pageref}
	{}
	{}}
\DeclareFieldFormat{pages}{#1} 
\renewbibmacro{in:}{%
	\ifentrytype{article}{}{\printtext{\bibstring{in}\intitlepunct}}}
\DeclareFieldFormat[article]{volume}{#1} 
\DeclareFieldFormat[article]{number}{\mkbibparens{#1}} 
\DeclareFieldFormat[article]{year}{\mkbibparens{#1}} 
\renewbibmacro*{journal+issuetitle}{%
	\usebibmacro{journal}%
	\setunit*{\addspace}%
	\printfield{volume}%
	\setunit{\addspace}%
	\printfield{year}%
	\setunit{\addcomma\addspace}%
	\printfield{pages}%
	\newunit}
\DeclareFieldFormat{labelnumberwidth}{\mkbibbrackets{#1}} 
\DeclareFieldFormat{labelnumber}{#1} 
\renewbibmacro*{note+pages}{%
	\printfield{note}%
	\setunit{\bibpagespunct}}
\AtBeginBibliography{}
\bibliography{bibliografia}
\makeatletter
\renewcommand*\l@section{\@tocline{1}{0pt}{0em}{}{}}
\renewcommand*\l@subsection{\@tocline{2}{0pt}{1.5em}{}{}}
\renewcommand*\l@subsubsection{\@tocline{3}{0pt}{3em}{}{}}
\makeatother
\patchcmd{\section}{\scshape}{\normalfont\Large\bfseries}{}{}
\patchcmd{\subsection}{\normalfont}{\normalfont\large}{}{}
\patchcmd{\subsection}{-.5em}{.5\linespacing}{}{}
\newtheorem{lemma}{Lemma}[section]

\newtheorem{proposition}[lemma]{Proposition}
\newtheorem{theorem}[lemma]{Theorem}
\theoremstyle{definition}

\newtheoremstyle{italicremark}{\topsep}{\topsep}{\itshape}{}{\bfseries}{.}{.5em}{}
\theoremstyle{italicremark}
\newtheorem{remark}[lemma]{Remark}
\numberwithin{equation}{section}
\newcommand{\R}{\mathbb R}
\newcommand{\Om}{\Omega}

\newcommand{\norm}[1]{\lVert#1\rVert}

\newcommand{\diam}{\operatorname{diam}}
\newcommand{\Tr}{\operatorname{tr}}

\newcommand{\I}{\mathcal I}
\newcommand{\Sph}{\mathbb S^1}

\usepackage[normalem]{ulem}

\title[Lindqvist's conjecture for the first eigenfunction in the plane]{Lindqvist's conjecture for the first eigenfunction \\ in the plane}
\author[M. Gallo]{Marco Gallo \orcidlink{0000-0002-3141-9598}}
\author[R. Moraschi]{Riccardo Moraschi \orcidlink{0009-0001-6049-5362}}
\address[M. Gallo]{\newline\indent Università Cattolica del Sacro Cuore (Dipartimento di Matematica e Fisica)
	\newline\indent
	Italy, Brescia, BS, Via della Garzetta 48, 25133}
\email{marco.gallo1@unicatt.it}
\address[R. Moraschi]{\newline\indent Università degli Studi di Pavia (Dipartimento di Matematica)
	\newline\indent
	Italy, Pavia, PV, Via Ferrata 1, 27100}
\email{r.moraschi1@campus.unimib.it}
\subjclass[2020]{{%
26B25, 
35B09, 
35B35, 
35B50, 
35B65, 
35E10, 
35J05, 
35J92, 
35P30, 
49Q10, 
52A10, 
52A40. 
}}
\keywords{First Dirichlet eigenfunction, $p$-Laplacian, Convex planar domains, Power concavity, Shape optimization, Optimal exponent, Rigidity, Stability, Legendre transform}

\begin{document}
\begin{abstract}
Let $p>1$ and let $\Omega\subset \mathbb{R}^2$ be a bounded convex domain. We consider the positive first Dirichlet eigenfunction $u$, solving
\[ -\Delta_p u=\lambda_{1,p}(\Omega)u^{p-1}\quad\text{in }\Omega,  \qquad u=0\quad\text{on }\partial\Omega.\]
We prove that the largest exponent $\alpha$ for which $u^\alpha$ is concave is maximized precisely by disks, thereby proving Lindqvist's conjecture \cite{Lindqvist1994} in the plane, a result which is new even for $p=2$. In the linear setting we also establish stability of the optimal exponent.
\end{abstract}

\maketitle
\vspace{-1em}
\setcounter{tocdepth}{2}
\begin{center}
\begin{minipage}{7.5cm}
\small
\tableofcontents
\end{minipage}
\end{center}

\section{Introduction}\label{sec:intro}
Let $p>1$ and let $\Om\subset\R^2$ be a bounded convex domain. We consider the first positive eigenfunction $u=u_\Om$ of the Dirichlet $p$-Laplacian, normalized by $\max_\Om u=1$, so that
\begin{equation}\label{eq:eigen}
 -\Delta_p u=\lambda_{1,p}(\Om)u^{p-1}\quad\text{in }\Om,
 \qquad u=0\quad\text{on }\partial\Om;
\end{equation}
here $\Delta_p u=\operatorname{div}(|\nabla u|^{p-2}\nabla u)$. When $p=2$ we simply write $\lambda_1$.

It is a classical fact that the first eigenfunction of the Laplacian on a convex domain is log-concave (i.e. $\log(u_\Om)$ is concave), by the work of Brascamp and Lieb~\cite{BrascampLieb1976}. The corresponding property for the $p$-Laplacian is due to Sakaguchi~\cite{Sakaguchi1987}; for bounded convex domains without a boundary smoothness assumption, see Kawohl and Novaga~\cite[Theorem~3.1]{KawohlNovaga2008} (see also \cite[Corollary 1.3 and Remark 1.4]{BorrelliMosconiSquassina2023}). 
A natural question is whether one can improve log-concavity to concavity of a positive power: while for some domains this is easy to show (consider for instance rectangles, where the eigenfunction is $1/2$-concave when $p=2$), only very recently \cite{LuTuerkoen} it has been proved that, when $p=2$, for any $\Omega$ there exists $\alpha>0$ such that the eigenfunction is $\alpha$-concave (i.e. $u_\Om^{\alpha}$ is concave). Nevertheless, such $\alpha$ cannot be chosen uniformly in $\Omega$ since, by \cite{Kennington1984}, for each $\alpha>0$ there exists a convex domain $\Omega_{\alpha}$ such that $u_{\Omega_\alpha}$ is not $\alpha$-concave. This leads to the study of 
\begin{equation}\label{eq:alpha}
 \alpha_p(\Om):=\sup\big\{\alpha>0:\ u_\Om^\alpha\text{ is concave in }\Om\big\},
\end{equation}
with the convention that the supremum of the empty set is zero. Notice that, if $u_\Om^\beta$ is concave, then so is $u_\Om^\alpha$ for every $0<\alpha\le\beta$; hence, if $\alpha_p(\Om)>0$, $u_\Om^\alpha$ is concave if and only if $0<\alpha\le\alpha_p(\Om)$ (for $\alpha=\alpha_p(\Om)$ see \cite[Property 3]{Kennington1984}). We also define $0$-concavity when $\log(u_\Omega)$ is concave. Moreover, $\alpha_p(\Om)$ is invariant under translations and dilations of the domain, as well as under positive rescalings of the eigenfunction. It is then natural to ask how large it can be as the domain varies in the class of bounded convex domains.

Lindqvist raised the question of whether the ball maximizes the optimal exponent of power concavity; see~\cite{Lindqvist1994} and \cite[Section 4, p.~188]{Lindqvist2000}. The existence of an optimal domain in the planar linear problem has been recently established by the 
authors in \cite{GalloMoraschiConcavity}, who study the concavity deficit as a functional of the domain. Their result leaves open the identification of the maximizer (see also Remark \ref{rem_new_conj}). 

Let us mention that, in a related direction, Henrot, Nitsch, Salani and Trombetti~\cite{HenrotNitschSalaniTrombetti2018} characterized ellipsoids by an optimal concavity property of the torsion function $u$, namely the convexity of $\sqrt{\max u-u}$. 
Related rigidity results based on optimal concavity
properties were also obtained by Salani~\cite{Salani2015}
for capacitary potentials.
These are other instances 
in which a concavity property of a solution determines the geometry of the domain.

\smallskip

In the present paper, we give a positive answer to Lindqvist's conjecture in dimension two showing, in addition, a rigidity result regarding the equality. We highlight the novelty of the result even in the linear case $p=2$, and that no additional regularity or strict convexity is required on $\Omega$.
\begin{theorem}[Lindqvist's conjecture in the plane]\label{thm:main}
 Let $p>1$, let $\Om\subset\R^2$ be a bounded convex domain and let $B$ be a disk. Then
 \[
 \alpha_p(\Om)\leq \alpha_p(B),
 \]
 and equality holds if and only if $\Om$ is a disk. 
\end{theorem}
Theorem~\ref{thm:main} follows from a more general comparison principle between the first eigenfunctions $u_1,u_2$ of two arbitrary bounded convex planar domains $\Omega_1$ and $\Omega_2$ with the same first eigenvalue, for any $p>1$. 
Roughly speaking, we compare $u_1$ and $u_2$ at points with the same logarithmic gradient, through the Legendre transforms of $-\log u_i$: unless $\Omega_1$ and $\Omega_2$ are translates, the difference of the radial second derivatives of these transforms must change sign on any circle centered at the origin   (Theorem~\ref{thm:bilinear}). Theorem~\ref{thm:main} then follows by choosing one of the two domains to be a disk, whose eigenfunction has the peculiarity that its dual is constant on each of these circles.

The uniqueness of the optimal domain suggests asking whether a domain whose optimal exponent is close to that of the disk must itself be close to a disk.   Combining the rigidity of our Theorem~\ref{thm:main} together with the sharp precompactness threshold established in \cite{GalloMoraschiConcavity} for $p=2$, we are here able to give a simple positive answer to this stability question.
In what follows we denote the Hausdorff distance of compact sets 
by $d_H$.

\begin{theorem}[Stability for the Laplacian]\label{thm:qualitative}
 Let $(\Om_k)_k$ be a sequence of bounded convex planar domains with $\lambda_1(\Om_k)=1$, and let $B$ be the disk centered at the origin with $\lambda_1(B)=1$. If $\alpha_2(\Omega_k)\to \alpha_2(B)$, 
 then
 \[
\inf_{c\in\R^2}d_H(\overline\Om_k,c+\overline B)\longrightarrow0.
 \]
 Equivalently, there exists a continuous nondecreasing function $\psi\colon[0,\infty)\to[0,\infty)$, vanishing at zero and positive on $(0,\infty)$, such that for every bounded convex domain $\Om \subset \R^2$ of eigenvalue one,
 \[
 \alpha_2(B)- \alpha_2(\Omega)\ge\psi\!\left(\inf_{c\in\R^2}d_H(\overline\Om,c+\overline B)\right).
 \]
\end{theorem}

The restriction to the planar setting is crucial
in our approach: in dimension two, the equation
provides enough information to control the difference
of two Hessians through their action on a single
nonzero vector (see Lemma \ref{lem:algebra}). This algebraic property fails in
higher dimensions. We refer to \cite{Squassina2026} for recent partial results in higher dimensions, including a local version of the conjecture (together with local quantitative stability) and a global one under symmetry conditions on $\Omega$.

\smallskip

From the point of view of shape optimization, the major difficulty in dealing with $\alpha_p(\Om)$ lies in its non-variational nature. Unlike common quantities (like the first eigenvalue), this functional is determined by pointwise second-order properties of the eigenfunction itself, rather than by the minimization of an energy.

The Legendre transform of $-\log u$ has already proved particularly effective in the study of Brunn--Minkowski inequalities for variational functionals
\cite{Colesanti2005,ColesantiCuoghiSalani2006,ColesantiFranciniLivshytsSalani2024}. In that setting, the construction of suitable subsolutions,
combined with the variational characterization of the functional under consideration, provides a natural mechanism for establishing the desired inequalities.

In the present problem, however, no analogous mechanism
seems available: even if a geometric transformation of an
eigenfunction improves its concavity and preserves a
suitable differential inequality, the improvement need
not be inherited by the first eigenfunction of the
transformed domain (see Remark~\ref{rem:symmetrization}).
Furthermore, although the Legendre transform provides a convenient framework for expressing the optimal concavity exponent, it does not by itself resolve the essential difficulty of the problem.
Indeed, one needs to compare directional second derivatives of genuine solutions of the dual equation, whereas the equation provides only a scalar constraint on the whole Hessian.

Our approach is based on a rigidity principle for the difference
of the Legendre transforms associated with two domains having
the same first eigenvalue.
The key idea is to reduce the comparison of radial second
derivatives to a first-order comparison for a suitable auxiliary
function. To this aim, a crucial observation lies in realizing
that, although the optimal exponent involves the Hessian of
the Legendre transform, the whole study of the
Hessian of the difference can be transferred to the gradient
of this auxiliary function. Although this gradient only encodes
the action of the Hessian along one direction, in dimension two
this information (combined with the equations) 
turns out to be sufficient to control
the entire Hessian (see Lemma~\ref{lem:algebra}).
As a consequence, the auxiliary function is itself a solution
of an elliptic equation to which the maximum principle and
Hopf's lemma apply.

An additional difficulty arises for $p\ne2$, owing to the singular or degenerate nature of the equation at the origin of the dual space. Since this point lies inside the region where the maximum principle argument has to be carried out, its treatment requires a separate rigidity argument.

\smallskip

The paper is organized as follows. In Subsection~\ref{sec:strategy} we describe the proof, emphasizing what changes in the nonlinear case. Section~\ref{sec:linear} contains the common ingredients and the technical ingredients for $p\ne2$, which are collected separately in Subsection~\ref{sec:nonlinear}. In Section~\ref{sec:linear-proof} we prove the main results, following the linear case and referring to the technical ingredients whenever needed for $p\ne2$.

\subsection{Idea of the proof}\label{sec:strategy}

Let us spend a few words on the strategy, which relies on a quite simple idea; we describe it for $p=2$. 
Let us consider two domains $\Om_1,\Om_2$ with eigenfunctions $u_1$ and $u_2$. The goal is to compare $\alpha_2(\Omega_1)$ and $\alpha_2(\Omega_2)$, 
where $\alpha_2(\Omega_i)$ is naturally strictly related to $D^2 u_i$. Naively, the two functions $u_1,u_2$ cannot be compared pointwise. Consider thus $w_i :=-\log(u_i)$ which, by known results, are strictly convex. The equations they solve are
$$\Delta w_i = \lambda_1(\Omega_i) + |\nabla w_i|^2 \quad \hbox{in $\Omega_i$}.$$
We see thus that, once the two domains are rescaled so that $\lambda_1(\Omega_1)=\lambda_1(\Omega_2)$ (operation which does not affect the values $\alpha_2(\Omega_i)$) we have $\Delta w_1 = \Delta w_2$ in the pairs of points where $\nabla w_1$ and $\nabla w_2$ coincide. This information about the Laplacians is generally not enough to describe the whole Hessians $D^2 w_i$, but this will be essentially the case in dimension two. 
The logarithmic transformation is what indeed makes the same-gradient points argument possible: as a matter of fact, being $w_i$ strictly convex and blowing up on $\partial \Omega_i$, its gradient $\nabla w_i$ is a bijection from $\Omega_i$ to $\R^2$ (see Lemma \ref{lem:linear-rank}). This means that the inverse functions $(\nabla w_i)^{-1}$ are both defined on $\R^2$: the eigenfunctions of all domains are thus encoded by functions defined on the same plane. 
As a consequence, proving $(\nabla w_1)^{-1} = (\nabla w_2)^{-1} + c$ for some $c \in \R^2$ will imply $(\nabla w_1)^{-1}(\R^2) = (\nabla w_2)^{-1}(\R^2)+ c$, that is, $\Omega_1 = \Omega_2+ c$, which is the claim.

For a $C^1$ strictly convex function $w$, the function $(\nabla w)^{-1}$ is well framed in the literature, and it corresponds to $\nabla v$, where $v$ is the \emph{Legendre transform} of $w$
\begin{equation}\label{eq:legendre-def}
 v(\xi):=\sup_{x\in\Om}\left(x\cdot\xi-w(x)\right),\qquad \xi\in\R^2;
\end{equation}
that is, $\nabla v = (\nabla w)^{-1}$. 
This notion will be particularly useful, also in light of the second order relation $D^2 v = (D^2 w \circ \nabla v)^{-1}$ on the Hessians.

To understand how we get that $\nabla v_1 - \nabla v_2$ is constant, let us observe the following fact. The concavity of $u^\alpha$ is a rank-one inequality for $D^2w$ (see \eqref{eq:power}). 
Since $D^2v=(D^2w\circ\nabla v)^{-1}$, in the dual plane it becomes a bound on a single second derivative, 
\begin{equation}\label{eq:dual-guide}
 \alpha\,\rho^2v_{\rho\rho}(\xi)\le1,\qquad \xi=\rho\theta\ne0,
\end{equation}
where $v_{\rho\rho}$ is the second derivative along the direction $\theta\in\Sph$. Thus, for a fixed domain, $\alpha_2(\Om)$ is the largest $\alpha$ satisfying \eqref{eq:dual-guide}, and indeed we prove that (see \eqref{eq:alpha-dual})
\begin{equation}\label{eq:key}
\alpha_2(\Om)=\frac1{\sup_{\xi\neq 0}\rho^2v_{\rho\rho}(\xi)}.
\end{equation}
This is the key formula for our comparisons: it expresses the optimal exponents of different domains through second derivatives of functions defined on the same plane.  
 Subtracting the equations satisfied by $v_1$ and $v_2$, we see that 
 \begin{equation}\label{eq_def_z_int}
 z:=v_1-v_2
 \end{equation}
 is, morally, a harmonic function (satisfying $\Tr(A D^2z)=0$ for a suitable matrix field $A$, see Lemma \ref{lem_eq_solvby_z}). 
 For such a function, a constant sign of $z_{\rho\rho}$ on a circle $\partial B_R(0)$ forces $z$ to be affine, which is the claim.
 Therefore, unless the domains are translates, $(v_1-v_2)_{\rho\rho}$ changes sign on every circle of the dual plane, and this is the comparison principle we need (Theorem~\ref{thm:bilinear}).
 The peculiarity of choosing one among $\Omega_1$ and $\Omega_2$ as the disk enters at this point: indeed, through its radial symmetry, the supremum in \eqref{eq:key} is attained on a \emph{whole} circle (whose radius is easily identified through the radial profile, see Proposition~\ref{prop:radial}). 
On this circle we can then exploit the abovementioned comparison and this allows us to compare $\alpha_2(\Omega)$ with $\alpha_2(B)$ for any possible $\Omega$.

To obtain information on $z_{\rho\rho}$ we exploit the strong maximum principle and Hopf's lemma. The idea is to transfer the whole study of the Hessian to the gradient of a suitable auxiliary function. For $i=1,2$ let
\[
h_i(\xi):=\xi\cdot\nabla v_i(\xi)-v_i(\xi),
\]
so that $(h_i)_\rho=\rho\,(v_i)_{\rho\rho}$. In terms of $h_i$, formula \eqref{eq:key} then reads
$
\alpha_2(\Om_i)=(\sup_{\xi\neq0}\,\rho\,(h_i)_\rho(\xi))^{-1}:
$
thus, although $\alpha_2(\Om_i)$ involves the Hessian of $-\log u_i$, it only depends on the gradient of $h_i$. To compare the two domains we thus consider
\[
h(\xi):=h_1(\xi)-h_2(\xi)=\xi\cdot\nabla z(\xi)-z(\xi),
\]
which satisfies $h_\rho=\rho\,z_{\rho\rho}$ (see \eqref{eq:euler_eq}). Hence, on every circle centered at the origin, $z_{\rho\rho}$ has the same sign as the normal derivative of $h$, and Hopf's lemma can be applied, once an elliptic equation is derived for $h$ (see \eqref{eq_per_h_b}). The applicability of Hopf's lemma and a maximum principle relies on suitable estimates which, in turn, strongly lean on dimension two (see \eqref{eq:euler_ineq} in Lemma~\ref{lem:algebra}).

The function $h$ also has a geometric meaning: indeed (recalled that $\nabla v_i(\xi)=x$ if $\nabla w_i(x)=\xi  $) we have 
\begin{equation}\label{eq:h-def}
 h(\xi) = 
 w_1\big((\nabla w_1)^{-1}(\xi)\big)-w_2\big((\nabla w_2)^{-1}(\xi)\big),
\end{equation}
which compares $w_1$ and $w_2$ at points with the same gradient. Such a relation, which will be not directly exploited in our proof, indeed highlights that the Legendre transform approach is not essential, but it allows to simplify the proof (see Remark~\ref{rem:physical} for some comments on a direct proof).

For $p\ne2$ the strategy is the same, with the Laplacian replaced by the weighted trace in \eqref{eq:log-p}; the only new difficulty is the origin of the dual plane, which corresponds to the maximum point of $u$ and where the equation is degenerate or singular (see Subsection~\ref{sec:nonlinear}). 

\medskip

\begin{remark}[On symmetrization and interpolation approaches]
\label{rem:symmetrization}
We briefly discuss why some natural geometric approaches
do not directly lead to a proof of Lindqvist's conjecture,
even in the linear case $p=2$.

First, it has been shown in \cite{GalloMoraschiConcavity}
that Schwarz symmetrization improves the concavity
properties of a function. In particular, if
$u_\Omega^\star$ denotes the Schwarz rearrangement
of $u_\Omega$ and $\alpha(u)$ denotes the best
concavity exponent of a function $u$, then $   \alpha(u_\Omega^\star)\geq\alpha(u_\Omega)$. 
However, $u_\Omega^\star$ is not, in general, the first
eigenfunction of the corresponding ball, and the
classical comparison results of Chiti \cite{Chiti1982}
do not seem to yield a comparison of the corresponding
concavity exponents.

A different natural approach (see also
\cite{Colesanti2005,ColesantiCuoghiSalani2006,
ColesantiFranciniLivshytsSalani2024})
consists in taking convex combinations of the Legendre
transforms associated with two eigenfunctions. More
precisely, setting
\[
    v_i=(-\log u_{\Omega_i})^*,
    \qquad
    v_t=(1-t)v_0+tv_1,
    \qquad
    u_t=e^{-v_t^*},
\]
one readily obtains, by \eqref{eq:key} and by the convexity of
the map $M\mapsto\Tr(M^{-1})$, 
\[
    \frac{1}{\alpha(u_t)}
    \leq
    \frac{1-t}{\alpha(u_{\Omega_0})}
    +\frac{t}{\alpha(u_{\Omega_1})}=
    \frac{1-t}{\alpha_2(\Omega_0)}
    +\frac{t}{\alpha_2(\Omega_1)},
    \qquad
    -\Delta u_t\leq\lambda_t u_t
    \quad\text{in }\Omega_t,
\]
where $\Omega_t=(1-t)\Omega_0+t\Omega_1$ and
$\lambda_t=(1-t)\lambda_1(\Omega_0)+t\lambda_1(\Omega_1) \geq \lambda_1(\Omega_t)$.
Nevertheless, these inequalities do not provide
a comparison between $\alpha(u_t)$ and
$\alpha_2(\Omega_t)$. In fact, $\alpha(u_t)$ may
even exceed the concavity exponent of a disk:
take $\Omega_0=B$, $\Omega_1=\sigma B$, where
$B$ is a disk centered at the origin and $\sigma>1$,
and let $t=1/2$. By scaling, $v_1(\xi)=v_0(\sigma\xi)$.
Hence, by \eqref{eq:key},
\[
    \alpha(u_{1/2})
    =\left(
    \sup_{\rho>0}
    \frac{\rho^2v_0''(\rho)+(\sigma\rho)^2v_0''(\sigma\rho)}{2}
    \right)^{-1}
    >\alpha_2(B)
\]
for $\sigma$ sufficiently large, since, by the proof of
Proposition~\ref{prop:radial}, maximizing sequences for
$\rho^2v_0''(\rho)$ stay away from both zero and infinity.
As a consequence, we see that such techniques do not easily imply the conjecture.
\end{remark}


\section{Preliminaries}\label{sec:linear}

\textbf{Notation.}
We denote by $u$ and $U$ the normalized first
eigenfunctions on $\Om$ and $B_R:=B_R(0)$,
respectively, by $w:=-\log u$ and $W:=-\log U$
their logarithmic profiles, and by $v:=w^*$ and
$V:=W^*$ their Legendre transforms; we identify radial functions with their radial profiles.
We write $x_c$ for the maximum point of $u$,
$\alpha_p(\Om)$ for the optimal concavity exponent
in \eqref{eq:alpha}, and $I_p$ for the matrix
in \eqref{eq:log-p}. Matrix inequalities $\preceq$ are understood in the sense
of quadratic forms, $d_H$ stands for the
Hausdorff distance between compact sets, and $\norm{A}=\sqrt{\Tr(A^T A)}$ denotes the Frobenius norm of a matrix $A$. Finally, writing $\xi=\rho\theta$ with $\rho=|\xi|>0$ and $\theta\in\Sph$, the subscripts $\rho$ and $\rho\rho$ denote the first and second derivatives along the direction $\theta$, namely
\[
 f_\rho(\xi)=\frac{d}{d\rho}f(\rho\theta)=\theta\cdot\nabla f(\xi),\qquad
 f_{\rho\rho}(\xi)=\frac{d^2}{d\rho^2}f(\rho\theta)=\theta\cdot D^2f(\xi)\,\theta.
\]

\subsection{Common ingredients}\label{sec:common}
Let us now prove some properties that hold for any $p>1$. We start by setting $w:=-\log u$, so that
$
 |\nabla u|^{p-2}\nabla u=-u^{p-1}|\nabla w|^{p-2}\nabla w,
$
and thus by \eqref{eq:eigen}, it holds 
\[\Delta_p w=\lambda_{1,p}(\Omega)+(p-1)|\nabla w|^p.\] At noncritical points, division by $|\nabla w|^{p-2}$ yields
\begin{equation}\label{eq:log-p}
 \Tr(I_p(\xi)D^2w)=(p-1)|\xi|^2+\lambda_{1,p}(\Omega)|\xi|^{2-p},
\end{equation}
where $\xi=\nabla w(x)$ and 
\[
 I_p(\xi):=I+(p-2)\frac{\xi\otimes\xi}{|\xi|^2};\] 
 notice that $I_2=I$ is simply the identity matrix. The scaling law $\lambda_{1,p}(t\Om)=t^{-p}\lambda_{1,p}(\Om)$ permits us to prescribe an eigenvalue without changing $\alpha_p$.

\smallskip

We start by recalling some standard facts of the logarithm of the eigenfunctions. The linear case $p=2$ is very well known, while a complete picture for $p\neq 2$ seems missing in the literature, thus we give some details for the reader's convenience.
\begin{proposition}
\label{prop:rank-p}
 Let $p>1$, and let $u$ be as in \eqref{eq:eigen}. The logarithmic profile $w=-\log u$ is strictly convex, belongs to $C^1(\Om)$, tends to $+\infty$ at $\partial\Om$, has a unique minimum $x_c$ (its only critical point) and is analytic with positive definite Hessian in $\Om\setminus\{x_c\}$.
\end{proposition}
\begin{proof}
 By interior $C^1$ regularity~\cite{Tolksdorf1984}, $w$ is differentiable. Its convexity follows from the log-concavity theorem recalled in the introduction, in particular~\cite[Theorem~3.1]{KawohlNovaga2008}. Since $\Om$ is convex, it satisfies an exterior cone condition at every
boundary point. Hence, for every $p>1$, $u\in C(\overline\Om)$ and $u=0$ on
$\partial\Om$ in the classical sense; see \cite[Corollary~4.2]{Trudinger1967}. In particular, $w=-\log u$ tends to
$+\infty$ at $\partial\Om$.

Since $w$ is convex, $u$ is quasiconcave and its critical points are exactly its maximum points. By \cite[Theorem~1.1 and Remark~1.2]{BorrelliMosconiSquassina2023}, applied to $f(t)=\lambda_{1,p}(\Om)\,t^{p-1}$, which is positive and locally Lipschitz in $(0,\infty)$ with $f(t)/t^{p-1}$ constant, $u$ has a unique maximum point $x_c$. Hence $x_c$ is the only critical point of $w$.

 On the connected set $\Om\setminus\{x_c\}$, the gradient does not vanish. The equation is locally uniformly elliptic there, and standard interior regularity and analyticity for analytic quasilinear elliptic equations apply~\cite{Tolksdorf1984,Morrey1958}. In particular \eqref{eq:log-p} holds classically. It remains to upgrade the convexity of $w$ to positive definiteness of its Hessian.

 The eigenfunction is analytic in $\Om\setminus\{x_c\}$ and, since $u$ is $\log$-concave by \cite[Theorem~3.1]{KawohlNovaga2008} (which does not require any regularity of $\partial\Om$), then $D^2w\succeq0$ there. 
 Moreover, $D^2w\succ0$ in $\Om\setminus\{x_c\}$ by the constant rank argument in \cite[Corollary~1.3 and proof of Corollary~1.5]{BorrelliMosconiSquassina2023} (see also \cite{SzekelyhidiWeinkove2016}). There $\partial\Om$ is assumed to be of class $C^2$, but only to obtain the $\log$-concavity of $u$, which is already available here; see also \cite[Remark~1.4]{BorrelliMosconiSquassina2023} and \cite[Theorem~1.3 with $q=p-1$]{GalloSquassina2025}.

Since $w$ is convex and $D^2w\succ0$ away from $x_c$, $w$ cannot be affine along any nontrivial segment. Hence $w$ is strictly convex in $\Om$.
\end{proof}

For a general eigenfunction $u$, we have the following useful formulation of the optimal exponent which, unlike the definition \eqref{eq:alpha}, only involves derivatives of $w$ at single points. 

\begin{proposition}
\label{prop:alpha-formula}
Let $p>1$, $\Om\subset\R^2$ be a bounded convex domain, $u$ be as in \eqref{eq:eigen} and $x_c$ be the maximum point of $u$. Then
\begin{equation}\label{eq:alpha-formula}
 \alpha_p(\Om)=\frac{1}{\sup\limits_{x\in\Om\setminus\{x_c\}}\nabla w(x)^T\bigl(D^2w(x)\bigr)^{-1}\nabla w(x)},
\end{equation}
where we convey $1/\infty=0$.
\end{proposition}

\begin{proof}
By Proposition \ref{prop:rank-p} 
$x_c$ is the only critical point of $w$, and $w$ is of class $C^2$ with $D^2w\succ 0$ in $\Om\setminus\{x_c\}$, hence $\nabla w^T(D^2w)^{-1}\nabla w$ is well defined and positive in $\Om\setminus\{x_c\}$, and its supremum belongs to $(0,+\infty]$. Fix $\alpha>0$. Observe that the condition $D^2(u^\alpha)\preceq0$ is equivalent to
\begin{equation}\label{eq:power}
 D^2w\succeq\alpha\,\nabla w\otimes\nabla w.
\end{equation}
Since congruence by an invertible matrix preserves positive
semidefiniteness, multiplying both sides of \eqref{eq:power}
by $(D^2w)^{-1/2}$ from the left and the right yields
\[
 I-\alpha\,q q^T\succeq0,
 \qquad q:=(D^2w)^{-1/2}\nabla w.
\]
Since $qq^T$ has eigenvalues $0$ and $|q|^2=q^Tq$, this is
equivalent to $\alpha \, q^T q 
\le1$, namely
\[
 \alpha\,\nabla w^T(D^2w)^{-1}\nabla w\le1.
\]
Therefore $D^2(u^\alpha)\preceq0$ in $\Om\setminus\{x_c\}$ if and only if $\alpha \le \big(\sup_{x\in\Om\setminus\{x_c\}}\nabla w(x)^T\bigl(D^2w(x)\bigr)^{-1}\nabla w(x)\big)^{-1}$.

For $p=2$, the usual characterization of concavity by the Hessian, together with continuity of $D^2(u^\alpha)$ at $x_c$, shows that $u^\alpha$ is concave in $\Om$ if and only if $D^2(u^\alpha)\preceq0$ in $\Omega$. 
For $p\ne2$ we argue as follows: by Proposition~\ref{prop:rank-p}, $u^\alpha\in C^1(\Om)\cap C^2(\Om\setminus\{x_c\})$; if $u^\alpha$ is concave, then clearly $D^2(u^\alpha)\preceq0$ in $\Om\setminus\{x_c\}$. Conversely, if $D^2(u^\alpha)\preceq0$ there, the derivative of the restriction of $u^\alpha$ to any segment in $\Om$ is nonincreasing, also across $x_c$ by its continuity; thus, arguing as in the last paragraph of the proof of Corollary~1.5 in \cite{BorrelliMosconiSquassina2023}, we obtain that $u^\alpha$ is concave in $\Om$.
\end{proof}

For the proof of Theorem~\ref{thm:main}, we need to identify the gradient values at which the disk attains its optimal power concavity. Let $R>0$, let $B_R:=B_R(0)$ and let $U=U(r)$, with $r=|x|$, be its radial first eigenfunction, normalized by $U(0)=1$. We set
\[
 W(r):=-\log U(r),\qquad 0\le r<R.
\]
\begin{proposition}
\label{prop:radial}
 For every $p>1$ and $R>0$, the function $W'\colon(0,R)\to(0,+\infty)$ is strictly increasing  and
 \begin{equation}\label{eq:radial-alpha}
 \alpha_p(B_R)=\min_{0<r<R}\frac{W''(r)}{W'(r)^2}\in(0,1).
 \end{equation}
 In particular, there is $r_*\in(0,R)$ such that $W''(r_*)=\alpha_p(B_R)\,W'(r_*)^2$.
\end{proposition}
\begin{proof}
 By the symmetry theorem of Gidas, Ni and Nirenberg (see e.g.~\cite{DamascelliSciunzi2004}) we have $U'<0$ on $(0,R)$. For brevity, we write $\derW:=W'$, so that $\derW=-U'/U>0$ on $(0,R)$. Moreover, by Proposition~\ref{prop:rank-p} we have $W''=\derW'>0$ on $(0,R)$. Since $U$ is radial and of class $C^1$ in $B_R$~\cite{Tolksdorf1984}, we have $U'(r)\to0$, and thus $\derW(r)\to0$, as $r\to0^+$. By the radial form of \eqref{eq:eigen} we have
 \begin{equation}\label{eq_rad_p}
 \frac{d}{dr} \left(-r|U'|^{p-2}U'\right)=\lambda_{1,p}(B_R)\,rU^{p-1} \quad \hbox{on $(0,R)$}.
 \end{equation}
 Since $-r|U'|^{p-2}U'=r(-U')^{p-1}$ vanishes at zero and $U(r)\to U(0)=1$ as $r\to0^+$, by de l'H\^opital's rule and \eqref{eq_rad_p} we get
\begin{equation}\label{eq_Hopital}
 \lim_{r\to0^+}\frac{\derW(r)^{p-1}}{r}=\lim_{r\to0^+}\frac{r(-U'(r))^{p-1}}{r^2}=\lim_{r\to0^+}\frac{\lambda_{1,p}(B_R)\,rU(r)^{p-1}}{2r}=\frac{\lambda_{1,p}(B_R)}{2}.
 \end{equation}
 The radial logarithmic equation reads
 \begin{equation}\label{eq:riccati}
 \derW'=\derW^2+\frac{\lambda_{1,p}(B_R)}{p-1}\derW^{2-p}-\frac{\derW}{(p-1)r}.
 \end{equation}
 Multiplying it by $\derW^{p-2}$, and since $\derW\to0$ and $\derW^{p-1}/r\to\lambda_{1,p}(B_R)/2$ as $r\to 0$, we get by \eqref{eq_Hopital}
 \begin{equation}\label{eq:radial-zero}
 \begin{aligned}
 \lim_{r\to0^+}\derW^{p-2}\derW'=\lim_{r\to0^+}\bigg(\derW^p+\frac{\lambda_{1,p}(B_R)}{p-1}-\frac{1}{p-1}\,\frac{\derW^{p-1}}{r}\bigg) =\frac{\lambda_{1,p}(B_R)}{2(p-1)},
 \end{aligned}
 \end{equation}
 that is, $\derW'\sim\lambda_{1,p}(B_R)\,\derW^{2-p}/(2(p-1))$ at zero. Furthermore, since $W$ diverges at $R$, $\derW$ diverges there as well.

 For $w(x)=W(|x|)$ and $x\ne0$, the gradient $\nabla w(x)=\derW(|x|)\,x/|x|$ is easily shown to be an eigenvector of $D^2w(x)$ with eigenvalue $\derW'(|x|)$;
 thus
 $(D^2w)^{-1}\nabla w=\nabla w/\derW'$ and hence by Proposition~\ref{prop:alpha-formula} it holds 
 \begin{equation*}
 \alpha_p(B_R) =\inf_{r\in(0,R)}\frac{\derW'(r)}{\derW^2(r)},
\end{equation*}
which is the claim. 
 This quotient is positive, and it tends to infinity at zero  by \eqref{eq:radial-zero}. Dividing \eqref{eq:riccati} by $\derW^2$, we see that it tends to one at $R$, and that it is less than one where $\derW^{p-1}>\lambda_{1,p}(B_R)\,r$, hence near $R$, because $p>1$. Therefore the infimum is attained in $(0,R)$ and belongs to $(0,1)$.
\end{proof}

As observed in \eqref{eq:log-p}, at equal logarithmic gradients the equation provides a scalar relation between Hessians. In dimension two, a weighted trace condition allows us to control their difference by its action on a single nonzero vector. Observe that this key fact is specific to dimension two: indeed, it is sufficient to consider $H=\operatorname{diag}(1,-1,0)$ ,
which satisfies $\Tr(H)=0$ and $He_3=0$, but $H\ne0$, thus $|\xi|\,\|H\|\le C|H\xi|$ (see \eqref{eq:euler_ineq} below) cannot hold. We refer to \eqref{eq_def_z_int} and Lemma \ref{lem_eq_solvby_z} for the specific $z$ and $A$ to which this lemma will be applied.

\begin{lemma}[Planar elliptic rigidity]\label{lem:algebra}
Let $\mathcal{O}\subset\R^2$ 
be open, let $A$ be a symmetric, locally uniformly positive definite matrix field of class $C^1$ on $\mathcal{O}$, and let $z\in C^3(\mathcal{O})$ satisfy $$\Tr(AD^2z)=0 \quad \hbox{in $\mathcal{O}$}.$$
Set $h(\xi):=\xi\cdot\nabla z(\xi)-z(\xi)$. Then, on every compact set $K\subset \mathcal{O}$,
\begin{equation}\label{eq:euler_eq}
\begin{gathered}
 \nabla h=D^2z\,\xi,\qquad h_\rho=\rho\,z_{\rho\rho},
\end{gathered}
\end{equation}
with bounds
\begin{equation}\label{eq:euler_ineq}
\begin{gathered}
 |\xi|\norm{D^2z}\le C_K|\nabla h|,\qquad |\Tr(AD^2h)|\le C_K|\nabla h|.
\end{gathered}
\end{equation}
In particular, $D^2z=0$ at every point $\xi\ne0$ where $\nabla h=0$, and $h$ satisfies 
\begin{equation}\label{eq_per_h_b}
\Tr(AD^2h) + b\cdot\nabla h =0\qquad \hbox{in $\mathcal{O}$}
\end{equation}
for some locally bounded $b$.
\end{lemma}
\begin{proof}
The definition of $h$ gives $\nabla h=D^2z\,\xi$, hence $h_\rho=\theta\cdot D^2z\,\xi=\rho\,z_{\rho\rho}$, which yields \eqref{eq:euler_eq}. Moreover,
\begin{equation}\label{eq_hess_h}
D^2h=D^2z+(\xi\cdot\nabla)D^2z.
\end{equation}
Let $0<m\le M$ bound the eigenvalues of $A$ on $K$ and fix $\xi\in K$; by the assumption, we have 
$\Tr\bigl(A(\xi)D^2z(\xi)\bigr)=0$. In an orthonormal eigenbasis of $D^2z(\xi)$, its eigenvalues $\mu_1,\mu_2$ satisfy  
$A_{11}\mu_1+A_{22}\mu_2=0$, where the diagonal entries $A_{ii}=e_i^T A e_i$, $i=1,2$, 
lie in $[m,M]$ by positive definiteness. 
Hence either $D^2z(\xi)=0$, or $\mu_1$ and $\mu_2$ are both nonzero, with opposite signs and $|\mu_1|/|\mu_2|=A_{22}/A_{11}\in[m/M,M/m]$; here we are strongly exploiting to be in dimension two. In both cases
\[
\norm{D^2z(\xi)}^2=\Tr\bigl((D^2z(\xi))^2\bigr)=\mu_1^2+\mu_2^2\le\bigl(1+(M/m)^2\bigr)\min\{\mu_1^2,\mu_2^2\}.
\]
On the other hand, if $\xi_1,\xi_2$ are the components of $\xi$ in this basis, then $|D^2z(\xi)\,\xi|^2=\mu_1^2\xi_1^2+\mu_2^2\xi_2^2\ge\min\{\mu_1^2,\mu_2^2\}\,|\xi|^2$. Combining the two inequalities, we obtain
\begin{equation}\label{eq:algebra}
|\xi|\,\norm{D^2z(\xi)}\le\sqrt{1+(M/m)^2}\,|D^2z(\xi)\,\xi|=\sqrt{1+(M/m)^2}\,|\nabla h(\xi)|,
\end{equation}
that is, $D^2z$ is controlled by its action on the single vector $\xi$. Finally, applying $\xi\cdot\nabla$ to the equation $\Tr(AD^2z)=0$, we get
\[
 \Tr(AD^2h)=-\Tr\bigl(((\xi\cdot\nabla)A)D^2z\bigr),
\]
and, since $A$ is of class $C^1$, the right-hand side is bounded on $K$ by $C|\xi|\,\norm{D^2z}\le C_K|\nabla h|$ (recall indeed $|\Tr(AB)|\leq \norm{A} \norm{B}$). This proves \eqref{eq:euler_ineq}. 

Finally, since by \eqref{eq:euler_ineq} we have $\Tr(A D^2h)=0$ where $\nabla h=0$, we can write
$$\Tr(AD^2h) = - b\cdot\nabla h, \qquad b(\xi):=
\begin{cases}
-\dfrac{\Tr(AD^2h)}
{|\nabla h|^2}\nabla h,
&\nabla h\ne0,\\[6pt]
0,&\nabla h=0,
\end{cases}$$
and $b$ is locally bounded by \eqref{eq:euler_ineq}.
\end{proof}

\subsection{Technical ingredients for \texorpdfstring{$p>1$}{p greater than 1}}\label{sec:nonlinear}
The following ingredients are needed only for $p\ne2$, since in this case some additional arguments are necessary to deal with nonregularity in the critical point $x_c$. 
Thus the reader interested only in $p=2$ may skip this subsection.

We retain the variables $w=-\log u$, $v=w^*$ and $\xi=\nabla w(x)$ of Subsection~\ref{sec:strategy}, with the coefficients in \eqref{eq:log-p}. 
Moreover, fixed $\xi \in \R^2$, by strict convexity and $w(x)\to +\infty$ 
 at the boundary, we observe that \eqref{eq:legendre-def} is attained in a unique maximum, which we denote by 
\begin{equation}\label{eq_X_xi}
X(\xi):=\operatorname*{argmax}_{x\in\Om}\left(x\cdot\xi-w(x)\right)\in \Omega, \quad \xi \in\R^2.
\end{equation}

As a first result, we show the differentiability of $v$ 
at zero, together with the continuity of $\xi \mapsto X(\xi)$ in $\xi=0$.
\begin{lemma}
\label{lem:dual-origin}
In the above notations, $v$ is differentiable at zero, with $\nabla v(0)=x_c$. Moreover, $X(\xi)\to x_c$ as $\xi \to 0$. 
\end{lemma}
\begin{proof}
This is a classical result (see e.g. 
\cite[Theorem~25.5, Theorem~26.3]{Rockafellar1970}). We give a short proof for reader's convenience. By the minimality of $X(\xi)$ for $w(x)-x\cdot\xi$,
we have
\[
0\le w(X(\xi))-w(x_c)
\le (X(\xi)-x_c)\cdot\xi
\le \diam(\Om)|\xi|.
\]
Since $w$ diverges at $\partial\Om$, this implies that
$X(\xi)$ stays in a compact subset of $\Om$ whenever
$\xi$ ranges in a compact set. Moreover,
$w(X(\xi))\to w(x_c)$ as $\xi\to0$.
By continuity of $w$ and uniqueness of its minimum,
every limit point of $X(\xi)$ must coincide with $x_c$,
and hence $X(\xi)\to x_c$.

By the definition of $v$ and the minimality of $x_c$
for $w$, recalling that $v(0)=-w(x_c)$, we have
\[
x_c\cdot\xi
\le v(\xi)-v(0)
=X(\xi)\cdot\xi-w(X(\xi))+w(x_c)
\le X(\xi)\cdot\xi.
\]
Consequently,
\[
0\le v(\xi)-v(0)-x_c\cdot\xi
\le |X(\xi)-x_c||\xi|=o(|\xi|),
\]
which proves that $v$ is differentiable at zero
with $\nabla v(0)=x_c$.
\end{proof}

In our argument, Lemma~\ref{lem:algebra} will apply 
with $\mathcal{O}=\R^2\setminus \{0\}$.
However, the strong maximum principle cannot be applied at the origin of the dual plane when $p\ne2$, where uniform ellipticity may fail. 
The following lemma supplies the missing information using only differentiability of $z$ at zero, excluding one-sided contact at the dual origin.

\begin{lemma}
\label{lem:central-order}
Let $R>0$ and let $z\in C^1(B_R)\cap C^2(B_R\setminus\{0\})$ satisfy $\Tr(AD^2z)=0$ in $B_R\setminus\{0\}$, where $A$ is symmetric, continuous and locally uniformly positive definite in $B_R\setminus\{0\}$. Set $h(\xi):=\xi\cdot\nabla z(\xi)-z(\xi)$ for $\xi\in B_R$. If $h$ has a local maximum or a local minimum at the origin, then $z$ is affine in a neighborhood of the origin.
\end{lemma}
\begin{proof}
Let $\ell(\xi):=z(0)+\nabla z(0)\cdot\xi$ be the first-order Taylor polynomial of $z$ at the origin. Since $D^2\ell=0$ and $\xi\cdot\nabla\ell(\xi)-\ell(\xi)=-z(0)=h(0)$ for every $\xi$, the function $z-\ell$ satisfies the same equation as $z$, and replacing $z$ with $z-\ell$ changes $h$ into $h-h(0)$. Hence we may assume that
$z(0)=0, \nabla z(0)=0$ and $h(0)=0$. Moreover, up to replacing $z$ with $-z$, which changes $h$ into $-h$, we may assume that $h$ has a local minimum at the origin, that is, $h\ge0$ in $B_r$ for some $r\in(0,R)$. We have to prove that $z=0$ in a neighborhood of the origin. First, we show that 
$z\ge0$ in $B_r$. Indeed, for every unit vector $\theta$,
\[
\frac{d}{d\rho}\Bigl(\frac{z(\rho\theta)}{\rho}\Bigr)=\frac{\rho\theta\cdot\nabla z(\rho\theta)-z(\rho\theta)}{\rho^2}=\frac{h(\rho\theta)}{\rho^2}\ge0\qquad\text{for }0<\rho<r,
\]
so that $z(\rho\theta)/\rho$ is nondecreasing in $\rho$, and 
\begin{equation}\label{eq:central-limit}
\lim_{\rho\to0^+}\frac{z(\rho\theta)}{\rho}=\theta\cdot\nabla z(0)=0,
\end{equation}
being $z(0)=0$ and $z$ is differentiable at the origin. Hence $z(\rho\theta)/\rho\ge0$ for $0<\rho<r$, which is the claim.

Thus $z$ attains its minimum in $B_r$ at the origin; notice that the strong maximum principle cannot be applied there, since the equation holds only in $B_R\setminus\{0\}$. We thus fix $r_0\in(0,r)$ and claim that $z$ vanishes at some point of $\partial B_{r_0}$. Otherwise, since $z$ is continuous and nonnegative, we set $m:=\min_{\partial B_{r_0}}z>0$ and compare $z$ with the cone $b(\xi):=m|\xi|/r_0$. For $\xi\ne0$, the matrix
\[
D^2b(\xi)=\frac{m}{r_0|\xi|}\Bigl(I-\frac{\xi\otimes\xi}{|\xi|^2}\Bigr)
\]
is positive semidefinite and nonzero. Since $A$ is positive definite and $\Tr(AD^2z)=0$, it follows that
\[
\Tr\bigl(AD^2(b-z)\bigr)=\Tr(AD^2b)>0\qquad\text{in }B_{r_0}\setminus\{0\},
\]
hence $b-z$ has no local maximum in $B_{r_0}\setminus\{0\}$. 
Therefore the maximum of $b-z$ on $\overline B_{r_0}$ is attained either at the origin, where $b-z=0$, or on $\partial B_{r_0}$, where $b-z=m-z\le0$. As a consequence $z\ge b$ in $B_{r_0}$, that is, $z(\rho\theta)/\rho\ge m/r_0>0$ for every $0<\rho<r_0$ and every unit vector $\theta$, which contradicts \eqref{eq:central-limit}.
\begin{center}
\begin{tikzpicture}[>=Stealth,font=\small,scale=1.2]
 \fill[blue!8] (-1.7,2.4)--(-1.7,1)--(0,0)--(1.7,1)--(1.7,2.4)--cycle;
 \draw[->,gray] (-2.1,0)--(2.2,0);
 \draw[->,gray] (0,-.2)--(0,2.7);
 \draw[gray,dotted] (-1.7,0)--(-1.7,1)--(1.7,1)--(1.7,0);
 \draw[blue!65!black,thick] (-1.7,1)--(0,0)--(1.7,1) node[right]{$b$};
 \draw[thick,domain=-1.7:-1.176,samples=30] plot (\x,{.5*\x*\x});
 \draw[thick,domain=1.176:1.7,samples=30] plot (\x,{.5*\x*\x}) node[right]{$z$};
 \draw[red!75!black,thick,densely dashed,domain=-1.176:1.176,samples=60] plot (\x,{.5*\x*\x});
 \node at (.8,1.85){$z\ge b$};
 \node[above left=-1pt] at (0,1){$m$};
 \node[anchor=base] at (1.7,-.33){$r_0$};
 \node[anchor=base] at (-1.75,-.33){$-r_0$};
 \node[anchor=base] at (-.15,-.33){$0$};
\end{tikzpicture}
\end{center}
Let finally $\xi_0\in\partial B_{r_0}$ be such that $z(\xi_0)=0$. Since $z\ge0$ in $B_r$, the function $z$ attains its minimum over the connected open set $B_r\setminus\{0\}$ at $\xi_0$. In this set $A$ is continuous and locally uniformly positive definite, and the strong maximum principle \cite[Theorem~3.5]{GilbargTrudinger2001} gives $z=0$ in $B_r\setminus\{0\}$; being  $z(0)=0$, we conclude.
\end{proof}

\section{Proof of the main results}\label{sec:linear-proof}
\subsection{Proof of Lindqvist's conjecture}
We follow the case $p=2$ and use the technical ingredients of Subsection~\ref{sec:nonlinear} only when $p\ne2$.
We first justify the inversion of the logarithmic gradient described in Subsection~\ref{sec:strategy}, together with standard properties of the Legendre transform.

\begin{lemma}
\label{lem:linear-rank}
 Let $p>1$ and let $u$ be as in \eqref{eq:eigen}. Then, the gradient of $w=-\log u$ is a bijection of $\Om$ onto $\R^2$. Moreover, the Legendre transform $v:=w^*$ belongs to $C^1(\R^2)$ and is analytic in $\R^2\setminus\{0\}$. Finally 
 \begin{gather}
 \nabla v=(\nabla w)^{-1} \quad \hbox{in $\R^2$}, \qquad D^2v=(D^2w\circ\nabla v)^{-1}\succ0 \quad  \hbox{in $\R^2\setminus\{0\}$},\label{eq:dual-hessian}\\
 \Tr\bigl(I_p(\xi)(D^2v)^{-1}\bigr)=(p-1)|\xi|^2+\lambda_{1,p}(\Om)|\xi|^{2-p}\quad \hbox{in $\R^2\setminus\{0\}$},\label{eq:dual-p}
 \end{gather}
 with $I_p$ as in \eqref{eq:log-p}. For $p=2$, the statements hold in the whole plane.
\end{lemma}

\begin{proof}
For $p=2$, the eigenfunction $u$ is analytic in $\Om$ and continuous on
$\overline\Om$ with zero boundary values, so that $w\to+\infty$ at $\partial\Om$.
Since $u$ is log-concave by \cite{BrascampLieb1976}, we have $D^2w\succeq0$, and
moreover $D^2w\succ0$ in $\Om$ by
\cite[Theorem~1.1 with $q=1$]{GalloSquassina2025}. For $p\ne2$, the
corresponding properties away from $x_c$, the strict convexity of $w$, the
uniqueness of the critical point and the divergence at the boundary follow from
Proposition~\ref{prop:rank-p}.

Properties \eqref{eq:dual-hessian} are classical; we comment them briefly for the
reader's convenience. Recall that, for every $\xi\in\R^2$, $X(\xi)\in\Om$ denotes
the unique maximum point of $x\mapsto x\cdot\xi-w(x)$ in $\Om$ (see \eqref{eq_X_xi}), so that
\[
v(\xi)=\xi\cdot X(\xi)-w(X(\xi)),\qquad \xi\in\R^2.
\]
Since $X(\xi)$ is an interior maximum point, we have $\nabla w(X(\xi))=\xi$, and
thus $\nabla w$ is surjective. Conversely, if $\nabla w(x)=\xi$ for some
$x\in\Om$, then $x$ is a critical point of the concave function
$y\mapsto y\cdot\xi-w(y)$, hence a maximum point, and $x=X(\xi)$ by uniqueness.
Therefore $\nabla w$ is a bijection of $\Om$ onto $\R^2$, and
$X=(\nabla w)^{-1}$.

Since $D^2w\succ0$ in $\Om\setminus\{x_c\}$ (in $\Om$ if $p=2$), by the inverse
function theorem $X$ is analytic in $\R^2\setminus\{0\}$ (in $\R^2$ if $p=2$), and
so is $v$. Differentiating the previous expression of $v$, by $\nabla w(X(\xi))=\xi$ we obtain $\nabla v=X$.

For $p\ne2$ it remains to consider the origin. By Lemma~\ref{lem:dual-origin}, $v$
is differentiable at zero with $\nabla v(0)=x_c=X(0)$, and
$\nabla v(\xi)=X(\xi)\to x_c$ as $\xi\to0$. Hence, for every $p>1$, $v\in C^1(\R^2)$
and the first identity in \eqref{eq:dual-hessian} holds in $\R^2$.

Finally, differentiating the identity $\nabla w(\nabla v(\xi))=\xi$ yields the Hessian formula and the equation for $w$ then gives \eqref{eq:dual-p}.
\end{proof}

Given $v_1, v_2$ two logarithmic Legendre transforms of domains with same eigenvalue, we exploit now \eqref{eq:dual-p} to derive the equation solved by $z:=v_1-v_2$.

\begin{lemma}
\label{lem_eq_solvby_z}
Let $\Om_1,\Om_2$ be bounded convex planar domains with the same first $p$-Laplace eigenvalue, and $v_1,v_2$ the logarithmic Legendre transforms of their eigenfunctions normalized as in \eqref{eq:eigen}. Then $z:=v_1-v_2$ solves
\begin{equation}\label{eq_eq_z_diff}
\Tr(AD^2z)=0 \qquad \hbox{in $\R^2\setminus\{0\}$}
\end{equation}
 for some matrix $A$ smooth, symmetric, positive definite, and locally uniformly elliptic away from
the origin. For $p=2$, the statements hold in the whole plane.
\end{lemma}

\begin{proof}
Recalling the equation satisfied by $v_1$ and $v_2$ \eqref{eq:dual-p}, since the two domains have the same first eigenvalue, subtracting them 
 we obtain
\[
\Tr(I_p(\xi)M_1^{-1})  -\Tr(I_p(\xi)M_0^{-1})=0
\]
where
$$ 
M_\tau:=(1-\tau)D^2v_2+\tau D^2v_1.
$$
Thus, by the fundamental theorem of calculus applied to $\tau \mapsto \Tr(I_p(\xi)M_\tau^{-1})$ and the previous relation, we have
$$\int_0^1\frac{d}{d\tau}
 \Tr(I_p(\xi)M_\tau^{-1})\,d\tau
 =0.$$
Differentiating $M_\tau M_\tau^{-1}=I$ and using $\frac{d}{d\tau} M_{\tau} = D^2z$ we obtain $
 \frac{d}{d\tau}M_\tau^{-1}
 =-M_\tau^{-1}D^2z\,M_\tau^{-1}$,
 thus by linearity of the trace we get
 $$\int_0^1
\Tr(I_p(\xi)M_\tau^{-1}D^2z\,M_\tau^{-1})\,d\tau
 =0;$$
 cyclicity property of the trace now implies
  $$\int_0^1
\Tr(M_\tau^{-1}I_p(\xi)M_\tau^{-1}D^2z)\,d\tau
 =0.$$
 Exploiting again the linearity of the trace, setting
 $$A(\xi):=\int_0^1
M_\tau^{-1}I_p(\xi)M_\tau^{-1}\,d\tau$$
we achieve \eqref{eq_eq_z_diff}. 
Since both $M_\tau$ and $I_p(\xi)$ are positive definite,
$A$ is smooth and locally uniformly elliptic away from
the origin.
For $p=2$, we have $I_2=I$, $A(\xi) = \int_0^1 M_{\tau}^{-2}d \tau$ and the same
conclusion holds on the whole plane.
\end{proof}

By Lemma~\ref{lem:linear-rank}, the points $x\in\Om\setminus\{x_c\}$ correspond bijectively to $\xi=\nabla w(x)\ne0$, and $\nabla w(x)^T(D^2w(x))^{-1}\nabla w(x)=\xi^TD^2v(\xi)\xi=|\xi|^2v_{\rho\rho}(\xi)$. Thus by Proposition \ref{prop:alpha-formula}, it holds
\begin{equation}\label{eq:alpha-dual}
 \alpha_p(\Om)=\frac{1}{\sup\limits_{\xi\ne0}|\xi|^2v_{\rho\rho}(\xi)},
\end{equation}
where the reciprocal of $+\infty$ is zero.

\smallskip

We move now to the main result of the paper: here we show that \eqref{eq_eq_z_diff} allows us to exclude a one-sided ordering of their radial second derivatives on an arbitrary circle; allowing a comparison for arbitrary domains of equal first eigenvalue.

\begin{theorem}
\label{thm:bilinear}\label{thm:bip}\label{cor:dual-circle}
 Let $\Om_1,\Om_2$ be bounded convex planar domains with the same first $p$-Laplace eigenvalue, and $v_1,v_2$ the logarithmic Legendre transforms of their eigenfunctions normalized as in \eqref{eq:eigen}. Unless the domains are translates, for every $R>0$,
 \begin{equation}\label{eq:bilateral}
 \min_{|\xi|=R}(v_1-v_2)_{\rho\rho}(\xi)<0<\max_{|\xi|=R}(v_1-v_2)_{\rho\rho}(\xi).
 \end{equation}
 In particular, for any fixed $R>0$,
\[
(v_1)_{\rho\rho}\le(v_2)_{\rho\rho}\ \text{ on }\{|\xi|=R\}
\quad\implies\quad
\Om_1=\Om_2+c\ \text{ for some }c\in\R^2.
\]
\end{theorem}
\begin{proof}
 Set $z:=v_1-v_2$ and $h(\xi):=\xi\cdot\nabla z(\xi)-z(\xi)$. By Lemma \ref{lem_eq_solvby_z} we obtain an equation for $z$ to which Lemma~\ref{lem:algebra} applies; for $p=2$ it applies also at zero.
 Assume now that $z_{\rho\rho}$ does not change sign on $\partial B_R$, say $z_{\rho\rho}\le0$ there, thus
\begin{equation}\label{eq_hrho_leq0}
 h_\rho=Rz_{\rho\rho}\le0 \quad \hbox{on $\partial B_R$}.
 \end{equation}
  Recall by \eqref{eq_per_h_b} 
  that $h$ solves a linear elliptic equation with a locally bounded drift, thus $h$ satisfies the standard strong maximum principle and Hopf's lemma 
 \cite[Lemma~3.4 and Theorem~3.5]{GilbargTrudinger2001}.
  If $h$ is not constant in $B_R$, the strong maximum principle
 excludes a maximum at any interior point for $p=2$, and at every nonzero interior point for $p\ne2$. In the latter case the maximum cannot be attained at the origin either: Lemma~\ref{lem:central-order} would imply that $z$ is affine near zero, and hence, by analyticity on the connected punctured plane and continuity at zero, affine on the whole plane, contradicting the nonconstancy of $h$. 
 Thus in both cases the maximum of $h$ on $\overline B_R$ is attained at some $\xi_+\in\partial B_R$, with $h<h(\xi_+)$ in $B_R$, and Hopf's lemma (in an interior tangent disk avoiding zero if $p\ne2$) gives $h_\rho(\xi_+)>0$, which is impossible due to \eqref{eq_hrho_leq0}.
 
 Hence $h$ is constant in $B_R$, so that $\nabla h=0$ in $B_R\setminus\{0\}$ and $D^2z=0$ in $B_R\setminus\{0\}$ by Lemma~\ref{lem:algebra}. Since $z$ is analytic on the connected set $\R^2\setminus\{0\}$ and continuous at zero, it is affine on the whole plane. Finally by $\nabla v_i(\R^2)=\Omega_i$, there exists $c\in \R^2$ such that $\Omega_1=\Omega_2+c$.
 Therefore, for domains that are not translates, $z_{\rho\rho}$ takes both signs on $\partial B_R$, that is, \eqref{eq:bilateral} holds.
\end{proof}

\begin{proof}[Proof of Theorem~\ref{thm:main}]
 By the invariance of $\alpha_p$ under translations and dilations, we may assume that $B$ is centered at the origin and that $\lambda_{1,p}(B)=\lambda_{1,p}(\Om)$. Let $v$ and $V$ be the logarithmic Legendre transforms of the normalized eigenfunctions $u$ on $\Om$ and $U$ on $B$, respectively, and let $W:=-\log U$.
 By Proposition~\ref{prop:radial}, the minimum of $W''/(W')^2$ is attained at some $r_*$ and equals $\alpha_p(B)$. Since $V$ is radial, \eqref{eq:dual-hessian} gives $V_{\rho\rho}(\xi)=1/W''(r_*)$ for $|\xi|=W'(r_*)$, and thus
  \[
 \frac{1}{W'(r_*)^2\,V_{\rho\rho}(\xi)}=\frac{W''(r_*)}{W'(r_*)^2}=\alpha_p(B)\qquad\text{for }|\xi|=W'(r_*).
 \]
 If $\Om$ is not a disk, then it is not a translate of $B$, and Theorem~\ref{thm:bilinear} gives a point $\xi_*$ with $|\xi_*|=W'(r_*)$ and $v_{\rho\rho}(\xi_*)>V_{\rho\rho}(\xi_*)$. Hence, by \eqref{eq:alpha-dual},
 \[
 \alpha_p(\Om)\le\frac{1}{W'(r_*)^2\,v_{\rho\rho}(\xi_*)}<\frac{1}{W'(r_*)^2\,V_{\rho\rho}(\xi_*)}=\alpha_p(B).\qedhere
 \]
\end{proof}

\begin{remark}[An approach in the original coordinates]\label{rem:physical}
The comparison with the disk can also be carried
out without resorting to the Legendre transform, which is thus 
not essential, even though it makes both the comparison argument and the identification of the
domains more transparent. 
We give just a glimpse for $p=2$. The
definition of $h$ in \eqref{eq:h-def} suggests considering
\begin{equation}\label{eq:P-def}
 P(x):=w(x)-W(y(x))=h(\nabla w(x)),
\end{equation}
where $y(x)\in B$ is the point such that
$\nabla W(y(x))=\nabla w(x)$. Differentiating $P$, and
recalling that the Hessians of $w$ and $W$ at these points
have the same trace, we obtain
\[
 (D^2w(x)-D^2W(y(x)))\nabla w(x)
 =-W''(|y(x)|)\nabla P(x);
\]
this is the counterpart of the first identity in
\eqref{eq:euler_eq}. As in \eqref{eq:algebra}, the planar
algebra allows us to control the difference of the
Hessians by $|\nabla P|$. Combining this observation with
Bochner's formula, we recover the analogue of the
elliptic inequality in \eqref{eq:euler_ineq}, namely
\[
 |\Delta P|\le C|\nabla P|
\]
locally away from $x_c$.
 Moreover, assuming that $u^{\alpha_2(B)}$ is concave,
\eqref{eq:power} and the choice of $r_*$ in
Proposition~\ref{prop:radial} yield $\partial_\nu P\le0$ on
the level set $\{|\nabla w|=W'(r_*)\}$; 
this corresponds to condition
\eqref{eq_hrho_leq0}.
A maximum principle then gives $P\le0$ in $\{|\nabla w|\le W'(r_*)\}$.

The main difference lies in the conclusion. 
The condition $P\le0$ gives
$|\nabla(W^{-1}\circ w)|\ge1$, which in turn implies
$W^{-1}(w(x))\ge|x|$. Hence $u(x)\le U(|x|)$ near
the origin, and the strong maximum principle  on $-\Delta(u-U)$ and analyticity
then give the desired rigidity. 
\end{remark}

\subsection{Stability for \texorpdfstring{$p=2$}{p = 2}}\label{sec:linear-stability}
We now prove Theorem~\ref{thm:qualitative}. For the stability argument we normalize $\lambda_1(\Om)=1$ and $B=B_{j_{0,1}}(0)$, where $j_{0,1}$ is the first positive zero of the Bessel function $J_0$; in this normalization, the radial eigenfunction of Proposition~\ref{prop:radial} is $U=J_0$. We now introduce the additive measure of concavity used in \cite{GalloMoraschiConcavity}. For $\beta>0$ we set
\begin{equation}\label{eq:I}
\I^\beta(\Om):=\min_{\substack{x,y\in\overline\Om\\t\in[0,1]}}
 \Big(u(tx+(1-t)y)^\beta-tu(x)^\beta-(1-t)u(y)^\beta\Big),
\end{equation}
where $u$ is the normalized first eigenfunction of the Laplacian in $\Om$. This functional is nonpositive, invariant under similarities, and vanishes precisely when $u^\beta$ is concave. 
The deficit is \begin{equation}\label{eq:exponent-deficit}
 \delta_2(\Om):=\alpha_2(B)-\alpha_2(\Om)\geq0 ,
\end{equation} while the additive concavity deficit is
\begin{equation}\label{eq:additive-deficit}
 D(\Om):=\I^{\alpha_2(B)}(B)-\I^{\alpha_2(B)}(\Om)=-\I^{\alpha_2(B)}(\Om)\geq 0.
\end{equation}

\begin{proof}[Proof of Theorem~\ref{thm:qualitative}]
 We first show that 
\begin{equation}\label{eq:disuguaglianza qualitativa}
 D(\Om)\le\frac{2}{e\,\alpha_2(B)}\,\delta_2(\Om)\qquad\text{if }\delta_2(\Om)<\frac{\alpha_2(B)}2,     
 \end{equation}
 so that $D(\Om_k)\to0$ whenever $\delta_2(\Om_k)\to0$, and it suffices to consider the case $D(\Om_k)\to0$. 
 Indeed, by
\cite[Proposition~2.5]{GalloMoraschiConcavity} we have 
\[
 |\I^\alpha(\Om)-\I^\beta(\Om)|
 \le\frac1e|\log\alpha-\log\beta|
\]
for every $\alpha,\beta\in(0,1]$. 
Setting $\beta:=\alpha_2(\Om)$ and assuming
$\delta_2(\Om)<\alpha_2(B)/2$, we get
$\beta>\alpha_2(B)/2$ and $\I^\beta(\Om)=0$. Hence
\[
 \begin{aligned}
 D(\Om)
 =\I^\beta(\Om)-\I^{\alpha_2(B)}(\Om)
 \le\frac1e\log\frac{\alpha_2(B)}{\beta}
 \le\frac{\alpha_2(B)-\beta}{e\beta}
 \le\frac{2}{e\,\alpha_2(B)}\delta_2(\Om),
 \end{aligned}
\] 
which is \eqref{eq:disuguaglianza qualitativa}.

Since from the radial bounds of Lindqvist~\cite{Lindqvist1994,Lindqvist2000} (see also~\cite{GalloMoraschiConcavity}) it holds  $\alpha_2(B)>1/2$, we may apply the 
precompactness result
~\cite[Theorem~1.7]{GalloMoraschiConcavity}. The supremum of $\I^{\alpha_2(B)}$ over all the convex sets is zero, attained on the disk, so $(\Om_k)_k$ is a maximizing sequence for $\I^{\alpha_2(B)}$. Up to translations and diameter normalization it is precompact in the class of nondegenerate convex domains. The continuity of $\I^{\alpha_2(B)}$ under nondegenerate Hausdorff convergence~\cite[Lemma~2.3]{GalloMoraschiConcavity} implies that every limit is a maximizer, hence a disk by Theorem~\ref{thm:main}. Thus along a subsequence and up to translations, the diameter-normalized domains $\Lambda_k:=\Om_k/\diam(\Om_k)$ converge in the Hausdorff sense to $B_{1/2}$. By scaling and continuity of $\lambda_1$,
\[
\diam(\Om_k)^2=\lambda_1(\Lambda_k)\longrightarrow\lambda_1(B_{1/2})=\diam(B)^2.
\]
Scaling back gives the desired convergence, up to translations. 

 It remains to obtain the estimate with a continuous modulus, that is, a continuous nondecreasing function $\psi\colon[0,\infty)\to[0,\infty)$, with $\psi(0)=0$ and $\psi>0$ on $(0,\infty)$, such that, for every bounded convex planar domain $\Om$ with $\lambda_1(\Om)=1$,
 \begin{equation}\label{eq:modulus}
\delta_2(\Om)\ge\psi\Bigl(\inf_{c\in\R^2}d_H(\overline\Om,c+\overline B)\Bigr).
 \end{equation}
 For $t>0$ let
 \[
 m(t):=\inf\Bigl\{\delta_2(\Om):\ \lambda_1(\Om)=1,\ \inf_{c\in\R^2}d_H(\overline\Om,c+\overline B)\ge t\Bigr\},
 \]
 that is, the smallest exponent deficit among the domains of eigenvalue one at distance at least $t$ from the disks of eigenvalue one, with $m(t):=\alpha_2(B)$ if there are no such domains. Observe that $0\le m\le\alpha_2(B)$, that $m$ is nondecreasing, and that $m(t)>0$ for every $t>0$ by \eqref{eq:disuguaglianza qualitativa}, since we have just shown that every maximizing sequence for $\I^{\alpha_2(B)}$ converges, up to translations, to $\overline B$ in the Hausdorff sense. 
 Thus $m$ would give \eqref{eq:modulus}, but it may fail to be continuous, and we replace it by
 \[
 \psi(t):=\int_0^t e^{-r}m(r)\,dr,\qquad t\ge0.
 \]
 This function is continuous and nondecreasing, $\psi(0)=0$,  $\psi(t)>0$ for $t>0$, and $\psi(t)\leq m(t)$. 
 Now let $\Om$ be as in \eqref{eq:modulus} and $t:=\inf_{c\in\R^2}d_H(\overline\Om,c+\overline B)$. If $t=0$, then \eqref{eq:modulus} is trivial, since $\psi(0)=0$. If $t>0$, the previous inequality gives $\delta_2(\Om)\ge m(t)\ge\psi(t)$, which is \eqref{eq:modulus}.
\end{proof}

\begin{remark}
The above proof shows that the conclusion of Theorem~\ref{thm:qualitative} holds also under the weaker assumption $D(\Om_k)\to0$, providing a continuous modulus for the deficit $D$ (which need not coincide with the one found for $\delta_2$).
\end{remark}

\medskip

\begin{remark}[Beyond Lindqvist's conjecture]\label{rem_new_conj}
In the linear case $p=2$, a related open question, arising
from \cite{GalloMoraschiConcavity}, is whether
\[
    \I^\beta(\Om)\leq\I^\beta(B)
    \qquad\text{for every }\beta\in(0,1].
\]
This question is stronger than Lindqvist's conjecture,
which only concerns the threshold at which
$\I^\beta(\Om)$ becomes negative, rather than the
magnitude of the concavity deficit itself.
For $\beta\leq\alpha_2(B)$, the above inequality
is immediate, and Theorem~\ref{thm:main} ensures that
it is strict whenever
$\alpha_2(\Om)<\beta\leq\alpha_2(B)$.
The case $\beta>\alpha_2(B)$ remains open.
Indeed, our comparison principle provides a pointwise
comparison of radial second derivatives on every
circle in the dual space, but does not yield a
comparison of the concavity deficits themselves.
The latter measure the maximal deviation of the
powers of the eigenfunctions from their chords
and thus involve genuinely nonlocal quantities.
\end{remark}

\raggedbottom
\begingroup
\renewcommand{\addcontentsline}[3]{}
\begin{samepage}
\section*{Funding}
All the authors are members of INdAM-GNAMPA.
M. Gallo is supported by the INdAM-GNAMPA project entitled
\emph{Aspetti geometrici e qualitativi di equazioni ellittiche e paraboliche}
(CUP E53C25002010001).
R. Moraschi was partially funded by the LYSM lab of CNRS and INdAM and by PRIN 2022 project 2022R537CS $NO^3$, CUP F53D23002810006, granted by the MUR and funded by the European Union -- Next Generation EU.

\par
\end{samepage}
\pagebreak[2]
\begin{samepage}
\section*{AI declaration}
After several months of investigating different
approaches, including extensive discussions with AI
tools, the main original idea underlying the proof presented in this paper was suggested by OpenAI ChatGPT 6. 
The authors subsequently checked, developed, simplified and refined the mathematical arguments, and reorganized their presentation to make the ideas more transparent.
OpenAI ChatGPT and Anthropic Claude were also used to assist in checking the arguments and revising the exposition of the manuscript. The authors take full responsibility for the final mathematical content.
\par
\end{samepage}

\endgroup

\printbibliography

\end{document}